\documentclass{amsart}

\usepackage{amsmath,amssymb,mathtools}
\usepackage[hidelinks]{hyperref}

\allowdisplaybreaks
\numberwithin{equation}{section}

\newtheorem{theorem}{Theorem}[section]
\newtheorem{proposition}[theorem]{Proposition}
\newtheorem{lemma}[theorem]{Lemma}
\newtheorem{corollary}[theorem]{Corollary}
\theoremstyle{definition}

\theoremstyle{remark}

\newcommand{\R}{\mathbb R}
\newcommand{\C}{\mathbb C}
\newcommand{\Sph}{\mathbb S^2}
\newcommand{\ii}{\mathrm i}
\newcommand{\dd}{\,\mathrm d}
\newcommand{\eps}{\varepsilon}
\newcommand{\Ree}{\operatorname{Re}}
\newcommand{\Imm}{\operatorname{Im}}
\newcommand{\norm}[1]{\left\lVert #1\right\rVert}
\newcommand{\abs}[1]{\left\lvert #1\right\rvert}

\title[Nonscattering Schr\"odinger maps below $4\pi$]
{Nonscattering relative solitary waves below $4\pi$ for two-dimensional Schr\"odinger maps}

\author[P.-H. Chung]{Pang-hung Chung}
\address{Department of Mathematics, Guangdong University of Education,
  Guangzhou 510640, People's Republic of China}
\email{penghongzhong@yahoo.com}

\author[D. Han]{Dan Han}
\address{Department of Mathematics, University of Louisville,
  Louisville, Kentucky 40292, USA}
\email{dan.han@louisville.edu}
\thanks{Dan Han is the corresponding author.}


\begin{document}

\begin{abstract}
Let \(Q\in H^1(\mathbb R^2)\) be the unique positive radial solution of $$-\Delta Q+Q-Q^3=0,$$ and set \(E_Q:=\int_{\mathbb R^2}Q(x)^2\,dx\). A family of smooth global degree-zero Schrödinger maps into \(\mathbb S^2\) is constructed whose energies lie in \((E_Q,4\pi)\) and which fail to scatter freely in both time directions. The resulting relative solitary waves realize a full right neighborhood of \(E_Q\) in energy, with all energies strictly below \((2+\sqrt3)\pi<4\pi\).

(submitted to the journal on Sep 6th, 2026)
\end{abstract}

\maketitle

\section{Introduction}

We study the Schr\"odinger map equation from the Euclidean plane into the unit sphere
$\Sph:=\{X\in\R^3:|X|=1\}$,
\begin{equation}\label{eq:LL}
 \partial_t\Phi=\Phi\times\Delta\Phi,
 \quad \Phi:\R\times\R^2\to\Sph,
 \quad E(\Phi(t)):=\frac12\int_{\R^2}\abs{\nabla\Phi(t,x)}^2\dd x.
\end{equation}
Here $t\in\R$, $x=(x_1,x_2)\in\R^2$,
$\partial_j:=\partial/\partial x_j$ for $j=1,2$,
$\nabla:=(\partial_1,\partial_2)$, and
$\Delta:=\partial_1^2+\partial_2^2$.
The energy is conserved, and for a solution we write simply
$E(\Phi):=E(\Phi(t))$.  The scaling
$\Phi(t,x)\mapsto\Phi(\lambda^2t,\lambda x)$, $\lambda>0$, preserves both the equation and the energy, so \eqref{eq:LL} is energy critical in two space dimensions.  The least energy of a nonconstant finite-energy harmonic map is $4\pi$; see H\'elein~\cite{Helein2002}.  The purpose of this paper is to show that, in the topologically trivial class, the condition $E(\Phi)<4\pi$ alone does not force free scattering.  More precisely, above the limiting energy determined by the nonlinear Schr\"odinger ground state we construct a degree-zero branch of relative solitary waves, still strictly below $4\pi$, that does not scatter in either time direction.

The dynamics near $4\pi$ depend strongly on the structural class.  In the $1$-equivariant class, solutions with energy below $4\pi$ are global and scatter~\cite{BIKT2013}; conditional global regularity is also known for subthreshold data with dispersed energy~\cite{Smith2013}.  On the other hand, finite-time blowup occurs in the degree-one equivariant class near the lowest harmonic-map energy~\cite{MRR2013,Perelman2014}.  The solutions constructed here are degree zero, have energy strictly below $4\pi$, and fail to scatter freely in both time directions.

Unless stated otherwise, a spatial integral with omitted domain or measure is a Lebesgue integral over $\R^2$.  Throughout, $\eps\in\R$ denotes the small high-carrier parameter; the nonscattering family will ultimately use sufficiently small $\eps>0$.  For a measurable function $f$ and $1\le q\le\infty$, define
\[
 \norm{f}_q:=\norm{f}_{L^q(\R^2)}:=
 \begin{cases}
  \bigl(\int_{\R^2}|f(x)|^q\dd x\bigr)^{1/q},&q<\infty,\\
  \operatorname*{ess\,sup}_{x\in\R^2}|f(x)|,&q=\infty.
 \end{cases}
\]
Thus $L^q$ is the corresponding normed function space; for vector-valued functions the Euclidean norm is used.  For a nonnegative integer $m$, set
\[
 \norm{f}_{H^m}^2:=
 \sum_{\substack{j,k\ge0\\j+k\le m}}
 \norm{\partial_1^j\partial_2^k f}_2^2.
\]
The space $H^m$ consists of functions for which the right-hand side is finite, with derivatives understood weakly; when the target is not specified, complex-valued functions are allowed, and $H^0=L^2$.  For $a\in\R^2$ and $\rho>0$, set
$B(a,\rho):=\{x\in\R^2:|x-a|<\rho\}$.
For a scalar family $a_\eps$ and $k\in\R$, we use
\[
 a_\eps=O(\eps^k)
 \quad\Longleftrightarrow\quad
 \limsup_{\eps\to0,\,\eps\ne0}\abs{\eps}^{-k}\abs{a_\eps}<\infty.
\]

Let
\[
 p:=(0,0,1)\in\Sph.
\]
We consider smooth finite-energy maps satisfying $\Phi(x)\to p$ as $|x|\to\infty$ at each fixed time.  Their degree is
\[
 \deg(\Phi):=\frac1{4\pi}\int_{\R^2}
 \Phi\cdot(\partial_1\Phi\times\partial_2\Phi)\dd x.
\]

To specify the notion of scattering used below, define
\[
 T_p\Sph:=\{X\in\R^3:X\cdot p=0\}.
\]
Functions in $\dot H^1$ are taken modulo constant vectors, with
$\norm{F}_{\dot H^1}:=\norm{\nabla F}_2$ for
$F\in\dot H^1(\R^2;\R^3)$.  For
$g\in L^1(\R^2)\cap L^2(\R^2)$ and $t\ne0$, define
\[
 (e^{\ii t\Delta}g)(x):=\frac1{4\pi\ii t}
 \int_{\R^2}e^{\ii|x-y|^2/(4t)}g(y)\dd y,
 \qquad e^{\ii0\Delta}g:=g.
\]
By $L^2$ unitarity this extends continuously to $L^2$, and through the gradient to $\dot H^1$.  For a tangent field $F=(F_1,F_2,0)$, define
\[
 \begin{gathered}
 S(t):=e^{t(p\times)\Delta},\qquad t\in\R,\\
 (S(t)F)_1+\ii(S(t)F)_2=e^{\ii t\Delta}(F_1+\ii F_2),
 \qquad (S(t)F)_3=0.
 \end{gathered}
\]
Here $p\times$ denotes the action $X\mapsto p\times X$ on $T_p\Sph$; the component formula gives the precise meaning of the free tangent flow.  We say that $\Phi$ scatters freely in the corresponding time direction if there exists
$U_\pm\in\dot H^1(\R^2;T_p\Sph)$ such that
\begin{equation}\label{eq:scattering-def}
 \norm{\Phi(t)-p-S(t)U_\pm}_{\dot H^1(\R^2;\R^3)}\longrightarrow0
 \qquad (t\to\pm\infty).
\end{equation}

Let $Q$ be the unique positive radial ground state satisfying
\begin{equation}\label{eq:Q}
 -\Delta Q+Q-Q^3=0,
 \qquad Q>0,
 \qquad Q\in H^1(\R^2).
\end{equation}
Define the energy constant determined by this ground state by
\[
 E_Q:=\int_{\R^2}Q(x)^2\dd x=\norm{Q}_2^2.
\]
The theorem below shows that $E_Q$ is exactly the limiting energy of the reconstructed branch.  Set also
\[
 R:=\frac{Q}{\sqrt2},
 \qquad
 \gamma_Q:=2E_Q-\int_{\R^2}Q^2\abs{\nabla Q}^2\dd x.
\]
For $\eps\in\R$ and a smooth function $U:\R^2\to\C$, we say that $U$ satisfies the exact envelope profile equation with parameter $\eps$ if
\begin{align}\label{eq:profile-exact}
 0={}&-\Delta U+U
 -\frac{2\abs{U}^2U}{1+\eps^2\abs{U}^2}
 +4\ii\eps\frac{\abs{U}^2\partial_1U}{1+\eps^2\abs{U}^2}
 \notag\\
 &+2\eps^2
 \frac{\overline U\bigl((\partial_1U)^2+(\partial_2U)^2\bigr)}
 {1+\eps^2\abs{U}^2}.
\end{align}

With the preceding notation in place, the main result can now be stated.

\begin{theorem}[Nonscattering family between the ground-state limiting energy and $4\pi$]\label{thm:main}
There exist $\eps_0>0$ and a smooth family of profiles
\[
 (-\eps_0,\eps_0)\ni\eps\longmapsto
 U_\eps\in\bigcap_{m\ge0}H^m(\R^2;\C)
\]
such that $U_0=R$, each $U_\eps$ satisfies \eqref{eq:profile-exact},
\[
 U_\eps(-x_1,x_2)=\overline{U_\eps(x_1,x_2)},
 \qquad
 U_\eps(x_1,-x_2)=U_\eps(x_1,x_2),
\]
and $U_\eps\to R$ in every $H^m(\R^2)$ as $\eps\to0$.

For every $0<|\eps|<\eps_0$, $t\in\R$, and $x\in\R^2$, define first
\begin{equation}\label{eq:zeps}
 z_\eps(t,x):=
 \eps e^{\ii[\eps^{-1}x_1+(1-\eps^{-2})t]}
 U_\eps(x_1-2\eps^{-1}t,x_2),
\end{equation}
and then define the sphere-valued map
\begin{equation}\label{eq:Phi-exact}
 \Phi_\eps(t,x):=
 \frac{\bigl(2\Ree z_\eps(t,x),\,2\Imm z_\eps(t,x),\,1-\abs{z_\eps(t,x)}^2\bigr)}
 {1+\abs{z_\eps(t,x)}^2}.
\end{equation}
Then $\Phi_\eps:\R\times\R^2\to\Sph$ is a smooth global degree-zero exact solution of \eqref{eq:LL}, and
\begin{equation}\label{eq:relative-wave}
 \Phi_\eps(t,x)
 =\begin{pmatrix}
  \cos((1+\eps^{-2})t)&-\sin((1+\eps^{-2})t)&0\\
  \sin((1+\eps^{-2})t)& \cos((1+\eps^{-2})t)&0\\
  0&0&1
 \end{pmatrix}
 \Phi_\eps\bigl(0,x-(2\eps^{-1}t,0)\bigr).
\end{equation}
Its energy approaches $E_Q$ from above; more precisely,
\[
 E(\Phi_\eps)=E_Q+\gamma_Q\eps^2+O(\eps^4),
 \qquad
 E_Q<(2+\sqrt3)\pi<4\pi,
 \qquad
 \gamma_Q>0.
\]
After decreasing $\eps_0$ if necessary,
\begin{equation}\label{eq:strict-sub4pi}
 E_Q<E(\Phi_\eps)<(2+\sqrt3)\pi<4\pi
 \qquad(0<\eps<\eps_0).
\end{equation}
Moreover, after a further decrease of $\eps_0$,
\begin{equation}\label{eq:moving-core}
 \inf_{t\in\R}
 \int_{B((2\eps^{-1}t,0),1)}\abs{\nabla\Phi_\eps(t,x)}^2\dd x
 \ge\int_{B(0,1)}Q(x)^2\dd x>0
\end{equation}
for all $0<\eps<\eps_0$.  Consequently, $\Phi_\eps$ does not scatter in the sense of \eqref{eq:scattering-def} in either time direction.
\end{theorem}

Formula \eqref{eq:Phi-exact} gives all three components of $\Phi_\eps$ explicitly.  Here ``exact'' means that the resulting map satisfies the original equation exactly.  The profile $U_\eps$ is locally uniquely determined by \eqref{eq:profile-exact} together with the symmetry conditions; no closed elementary formula for $U_\eps$ is asserted.

The same branch also yields a precise interval statement for the energies that are actually attained.

\begin{corollary}[An attained energy interval to the right of the limiting ground-state energy]\label{cor:energy-interval}
The constant $\eps_0$ in Theorem~\ref{thm:main} may be chosen so small that
\begin{equation}\label{eq:energy-image}
 \begin{aligned}
 \{E(\Phi_\eps):0<\eps<\eps_0/2\}
 &=\bigl(E_Q,E(\Phi_{\eps_0/2})\bigr)\\
 &\subset(E_Q,4\pi).
 \end{aligned}
\end{equation}
Thus every energy in this right neighborhood is attained by a smooth global degree-zero solution that fails to scatter in both time directions, and
$E(\Phi_{\eps_0/2})<(2+\sqrt3)\pi$.
\end{corollary}

The interval $(E_Q,4\pi)$ records the energy location of the family.  The pointwise realization of every energy proved here covers only the right neighborhood in Corollary~\ref{cor:energy-interval}; we do not claim that the entire interval $(E_Q,4\pi)$ is filled by this branch, nor do we decide whether a nonscattering solution exists at the endpoint $E_Q$.

The proof combines an exact carrier--envelope transform, an implicit-function argument on a symmetry subspace, a second-order energy expansion, and a persistent moving local-energy core.

\section{The exact high-carrier equation and the envelope standing-wave branch}

For $z\in\C$, define the inverse stereographic projection from the north-pole chart by
\begin{equation}\label{eq:stereo}
 \mathfrak s(z):=
 \frac{(2\Ree z,\,2\Imm z,\,1-\abs{z}^2)}{1+\abs{z}^2}.
\end{equation}
If $z:\R\times\R^2\to\C$ is smooth and
$\Phi(t,x):=\mathfrak s(z(t,x))$, then \eqref{eq:LL} is equivalent to
\begin{equation}\label{eq:SM}
 \ii\partial_tz+\Delta z
 =\frac{2\bar z}{1+\abs{z}^2}
  \bigl((\partial_1z)^2+(\partial_2z)^2\bigr),
\end{equation}
and for each fixed $t\in\R$,
\begin{equation}\label{eq:stereo-energy}
 E(\Phi(t))
 =2\int_{\R^2}\frac{\abs{\nabla z(t,x)}^2}{(1+\abs{z(t,x)}^2)^2}\dd x.
\end{equation}

The first ingredient is an exact reduction that removes the rapid carrier oscillation without introducing an approximation.

\begin{proposition}[Exact carrier--envelope transform]\label{prop:carrier}
Fix $\eps\ne0$ and a smooth function $w:\R\times\R^2\to\C$, and define
\[
 z(t,x):=\eps e^{\ii(\eps^{-1}x_1-\eps^{-2}t)}
 w\bigl(t,x-(2\eps^{-1}t,0)\bigr).
\]
Then $z$ satisfies \eqref{eq:SM} if and only if $w$ satisfies
\begin{align}
 \ii\partial_tw+\Delta w
 ={}&-\frac{2\abs{w}^2w}{1+\eps^2\abs{w}^2}
 +4\ii\eps\frac{\abs{w}^2\partial_1w}{1+\eps^2\abs{w}^2}
 \notag\\
 &+2\eps^2\frac{\bar w\bigl((\partial_1w)^2+(\partial_2w)^2\bigr)}
 {1+\eps^2\abs{w}^2}.
 \label{eq:envelope}
\end{align}
In particular, the leading equation as $\eps\to0$ is
\[
 \ii\partial_tw+\Delta w+2\abs{w}^2w=0.
\]
\end{proposition}

\begin{proof}
In the following computation, $w$ and its spatial derivatives are evaluated at
$(t,x-(2\eps^{-1}t,0))$.  Direct differentiation gives
\begin{align*}
 (\ii\partial_t+\Delta)z
 &=\eps e^{\ii(\eps^{-1}x_1-\eps^{-2}t)}
   (\ii\partial_tw+\Delta w),\\
 \partial_1z
 &=e^{\ii(\eps^{-1}x_1-\eps^{-2}t)}
   (\ii w+\eps\partial_1w),\\
 \partial_2z
 &=\eps e^{\ii(\eps^{-1}x_1-\eps^{-2}t)}\partial_2w,
\end{align*}
and
\begin{align*}
 (\partial_1z)^2+(\partial_2z)^2
 =e^{2\ii(\eps^{-1}x_1-\eps^{-2}t)}
 \bigl[-w^2+2\ii\eps w\partial_1w
 +\eps^2((\partial_1w)^2+(\partial_2w)^2)\bigr].
\end{align*}
Substitution into \eqref{eq:SM} and cancellation of the common factor yield \eqref{eq:envelope}.
\end{proof}

Let $U:\R^2\to\C$ be smooth and set $w(t,x):=e^{\ii t}U(x)$.  Substitution into \eqref{eq:envelope} shows that $e^{\ii t}U$ is a standing wave if and only if $U$ satisfies \eqref{eq:profile-exact}.  By \eqref{eq:Q},
$R=Q/\sqrt2$ satisfies
\begin{equation}\label{eq:R}
 -\Delta R+R-2R^3=0.
\end{equation}

For every nonnegative integer $m$, let $\mathcal X^m$ denote the real Banach space, with the $H^m$ norm,
\[
 \mathcal X^m:=\left\{U\in H^m(\R^2;\C):
 \begin{array}{l}
 U(-x_1,x_2)=\overline{U(x_1,x_2)},\\
 U(x_1,-x_2)=U(x_1,x_2)
 \end{array}\right\},
\]
where the reflection identities are understood almost everywhere.  On real-valued functions define
$L_\pm:H^2(\R^2;\R)\to L^2(\R^2;\R)$ by
\[
 L_+:=-\Delta+1-6R^2,
 \qquad
 L_-:=-\Delta+1-2R^2.
\]
The same differential expressions will also be used on higher Sobolev spaces.  Uniqueness and nondegeneracy of the NLS ground state imply~\cite{Kwong1989,Weinstein1985}
\begin{equation}\label{eq:kernels}
 \ker L_+=\operatorname{span}\{\partial_1R,\partial_2R\},
 \qquad
 \ker L_-=\operatorname{span}\{R\}.
\end{equation}

The kernel information in \eqref{eq:kernels} removes the symmetry-induced zero modes on the chosen subspace and permits a local implicit-function construction.

\begin{theorem}[Exact envelope standing-wave branch]\label{thm:branch}
There exist $\eps_0>0$ and a unique local smooth curve
\[
 (-\eps_0,\eps_0)\ni\eps\longmapsto U_\eps\in\mathcal X^4
\]
such that
\begin{equation}\label{eq:branch}
 U_0=R,
 \qquad
 U_\eps\text{ satisfies }\eqref{eq:profile-exact}.
\end{equation}
After decreasing $\eps_0$, the function $U_\eps$ belongs to every $H^m$ and depends smoothly on $\eps$ in every $H^m$.  Define
\[
 A:=\frac12\left.\partial_\eps^2U_\eps\right|_{\eps=0}.
\]
Then $A:\R^2\to\R$ is smooth and real valued, and for every fixed nonnegative integer $m$,
\begin{equation}\label{eq:Uexp}
 \norm{U_\eps-R+\ii\eps\partial_1R-\eps^2A}_{H^m}
 =O(\eps^3),
 \qquad \eps\to0.
\end{equation}
\end{theorem}

\begin{proof}
By the two-dimensional Sobolev product estimates, the left-hand side of \eqref{eq:profile-exact} defines a smooth real map near $(0,R)$,
\[
 (-1,1)\times\mathcal X^4\longrightarrow\mathcal X^2.
\]
Take real-valued $a,b\in H^4(\R^2)$ with $a+\ii b\in\mathcal X^4$.  The real Fr\'echet derivative with respect to $U$ at $(0,R)$ is
\begin{equation}\label{eq:linearization}
 a+\ii b\longmapsto L_+a+\ii L_-b.
\end{equation}
In $\mathcal X^4$, the function $a$ is even in both coordinates, whereas $b$ is odd in $x_1$ and even in $x_2$; hence all three zero modes in \eqref{eq:kernels} are excluded.  To obtain precisely the isomorphism required by the implicit-function theorem, first regard $L_\pm$ as self-adjoint Fredholm operators $H^2\to L^2$ on the corresponding reflection subspaces.  Their kernels vanish there, so their ranges are the full corresponding $L^2$ subspaces.  If the right-hand side belongs to $H^2$, standard elliptic regularity upgrades the resulting $H^2$ solution to $H^4$.  Therefore \eqref{eq:linearization} is a bijection $\mathcal X^4\to\mathcal X^2$; the bounded inverse theorem makes it a bounded isomorphism, and the Banach-space implicit-function theorem yields the unique local $\mathcal X^4$ curve \eqref{eq:branch}.

It remains to justify smoothness of the same branch in every Sobolev order.  Rewrite \eqref{eq:profile-exact} as
\begin{equation}\label{eq:elliptic-bootstrap}
 (-\Delta+1)U_\eps
 =\frac{2\abs{U_\eps}^2U_\eps}{1+\eps^2\abs{U_\eps}^2}
 -4\ii\eps\frac{\abs{U_\eps}^2\partial_1U_\eps}{1+\eps^2\abs{U_\eps}^2}
 -2\eps^2\frac{\overline{U_\eps}\bigl((\partial_1U_\eps)^2+(\partial_2U_\eps)^2\bigr)}{1+\eps^2\abs{U_\eps}^2}.
\end{equation}
For every integer $m\ge4$, the two-dimensional Sobolev product and embedding theorems make the right-hand side a smooth map from $H^m$ to $H^{m-1}$, while
$1+\eps^2\abs{U_\eps}^2\ge1$.  Repeatedly applying the fixed elliptic isomorphism
$(-\Delta+1)^{-1}:H^{m-1}\to H^{m+1}$ to \eqref{eq:elliptic-bootstrap} gives $U_\eps\in H^m$ for all $m$.  The same argument applied successively to parameter difference quotients or parameter derivatives gives smooth dependence on $\eps$ in every $H^m$.  In particular, $U_\eps\to R$ in every $H^m$.

Differentiate \eqref{eq:profile-exact} along the branch at $\eps=0$.  Its explicit $\eps$-derivative is $4\ii R^2\partial_1R$.  Differentiating \eqref{eq:R} in $x_1$ gives $L_+\partial_1R=0$, hence
\[
 L_-\partial_1R=(L_++4R^2)\partial_1R=4R^2\partial_1R.
\]
Combining this with \eqref{eq:linearization} yields
$\partial_\eps U_\eps|_{\eps=0}=-\ii\partial_1R$.  Moreover, \eqref{eq:profile-exact} is invariant under
$(\eps,U)\mapsto(-\eps,\overline U)$; local uniqueness gives
$U_{-\eps}=\overline{U_\eps}$.  Thus $\Ree U_\eps$ is even in $\eps$ and $\Imm U_\eps$ is odd, so the second derivative at zero is real valued.  Taylor expansion with
$A=\frac12\partial_\eps^2U_\eps|_{\eps=0}$ gives \eqref{eq:Uexp}.
\end{proof}

\section{Spherical reconstruction, the limiting ground-state energy, and the second-order expansion}

Fix $0<|\eps|<\eps_0$.  The coordinate $z_\eps$ was defined in \eqref{eq:zeps}; by \eqref{eq:Phi-exact} and \eqref{eq:stereo},
\[
 \Phi_\eps(t,x)=\mathfrak s(z_\eps(t,x)).
\]
Proposition~\ref{prop:carrier} and Theorem~\ref{thm:branch} show that $\Phi_\eps$ is a smooth global solution of \eqref{eq:LL}.  Multiplication by a complex phase corresponds to rotation about the third axis, and
\[
 z_\eps(t,x)
 =e^{\ii(1+\eps^{-2})t}
 z_\eps\bigl(0,x-(2\eps^{-1}t,0)\bigr),
\]
which gives \eqref{eq:relative-wave}.  Since $U_\eps\to R$ in high Sobolev norms, Sobolev embedding yields
\begin{equation}\label{eq:chart-small}
 \sup_{t,x}\abs{z_\eps(t,x)}
 =|\eps|\norm{U_\eps}_\infty\longrightarrow0
 \qquad(\eps\to0).
\end{equation}
Also $z_\eps(t,x)\to0$ as $|x|\to\infty$.  Hence the image lies in one contractible chart.  For $\sigma\in[0,1]$, the maps
$\mathfrak s(\sigma z_\eps(0,\cdot))$ give a homotopy from $\Phi_\eps(0)$ to the constant map; consequently $\deg(\Phi_\eps)=0$.

At $t=0$, \eqref{eq:stereo-energy} gives the exact energy formula
\begin{equation}\label{eq:energy-exact}
 E(\Phi_\eps)
 =2\int_{\R^2}
 \frac{\abs{\ii U_\eps+\eps\partial_1U_\eps}^2
       +\eps^2\abs{\partial_2U_\eps}^2}
 {(1+\eps^2\abs{U_\eps}^2)^2}\dd x.
\end{equation}

Before expanding the energy, it is useful to identify the endpoint of the reconstructed branch and locate it strictly below $4\pi$.

\begin{lemma}[Limiting ground-state energy]\label{lem:Qbelow}
The limiting energy associated with the ground state $Q$ is
\begin{equation}\label{eq:Qbelow-explicit}
 \lim_{\substack{\eps\to0\\\eps\ne0}}E(\Phi_\eps)
 =2\int_{\R^2}R^2\dd x=E_Q,
 \qquad 0<E_Q<(2+\sqrt3)\pi<4\pi.
\end{equation}
\end{lemma}

\begin{proof}
Since $U_\eps\to R$ in $H^4$ and hence in $L^\infty$,
\begin{align*}
 \norm{\ii U_\eps+\eps\partial_1U_\eps-\ii R}_2
 &\le\norm{U_\eps-R}_2+|\eps|\norm{\partial_1U_\eps}_2\longrightarrow0,\\
 |\eps|\norm{\partial_2U_\eps}_2&\longrightarrow0,\\
 \norm{(1+\eps^2|U_\eps|^2)^{-2}-1}_\infty&\longrightarrow0.
\end{align*}
Thus the integrand in \eqref{eq:energy-exact} converges in $L^1$, and
\[
 \lim_{\substack{\eps\to0\\\eps\ne0}}E(\Phi_\eps)
 =2\int_{\R^2}R^2\dd x
 =\int_{\R^2}Q^2\dd x=E_Q>0.
\]
For every $f\in H^1(\R^2)$, the sharp two-dimensional Gagliardo--Nirenberg inequality is~\cite{Weinstein1983}
\begin{equation}\label{eq:GN}
 \norm{f}_4^4
 \le \frac{2}{E_Q}\norm{f}_2^2\norm{\nabla f}_2^2.
\end{equation}
Choose the explicit radial test function
\begin{equation}\label{eq:test-function}
 f(x):=(1+\abs{x}^2)^{-(2+\sqrt3)/2}.
\end{equation}
Direct polar integration gives
\[
 \norm{f}_2^2=\frac{\sqrt3-1}{2}\pi,
 \qquad
 \norm{\nabla f}_2^2=\frac{3+\sqrt3}{6}\pi,
 \qquad
 \norm{f}_4^4=\frac{2\sqrt3-3}{3}\pi,
\]
and hence
\[
 \frac{\norm{f}_4^4}{\norm{f}_2^2\norm{\nabla f}_2^2}
 =\frac{2}{(2+\sqrt3)\pi}.
\]
Substitution into \eqref{eq:GN} gives $E_Q\le(2+\sqrt3)\pi$.  Equality in the sharp Gagliardo--Nirenberg inequality occurs precisely for the optimizer family generated from $Q$ by phase, scaling, translation, and multiplication by a constant.  Those optimizers decay exponentially, whereas \eqref{eq:test-function} decays only algebraically, so equality is impossible here.  Therefore
\[
 E_Q<(2+\sqrt3)\pi.
\]
Finally, $2+\sqrt3<4$ is equivalent to $\sqrt3<2$, proving \eqref{eq:Qbelow-explicit}.
\end{proof}

The endpoint requires a small clarification.  Formula \eqref{eq:zeps} is defined only for nonzero $\eps$, and \eqref{eq:Phi-exact}, \eqref{eq:chart-small}, and \eqref{eq:Qbelow-explicit} give
\begin{align*}
 \sup_{t\in\R}\norm{\Phi_\eps(t)-p}_\infty
 &\le2|\eps|\norm{U_\eps}_\infty\longrightarrow0,\\
 \norm{\Phi_\eps(t)-p}_{\dot H^1}^2
 &=2E(\Phi_\eps)\longrightarrow2E_Q>0.
\end{align*}
Thus $E_Q$ is the limiting energy of the branch, not the energy of the uniform limiting map $p$, whose energy is zero.  No sphere-valued nonscattering solution of energy $E_Q$ is constructed at $\eps=0$.

The Pohozaev identities for \eqref{eq:R} give
\begin{equation}\label{eq:Pohozaev}
 \int_{\R^2}R^2\dd x
 =\int_{\R^2}\abs{\nabla R}^2\dd x
 =\int_{\R^2}R^4\dd x
 =\frac{E_Q}{2}.
\end{equation}

The second-order energy coefficient depends on a single scalar pairing involving $A$; the next identity computes this quantity exactly.

\begin{lemma}\label{lem:Ainner}
The second-order coefficient in \eqref{eq:Uexp} satisfies
\begin{equation}\label{eq:Ainner}
 \int_{\R^2}RA\dd x
 =\frac{E_Q}{8}-\int_{\R^2}R^2\abs{\nabla R}^2\dd x.
\end{equation}
\end{lemma}

\begin{proof}
Substitute \eqref{eq:Uexp} into \eqref{eq:profile-exact} and compare the real parts of the $\eps^2$ coefficients.  This gives
\begin{equation}\label{eq:Aeq}
 L_+A+2R^5+4R^2\partial_1^2R+2R(\partial_2R)^2=0.
\end{equation}
Differentiating the frequency-scaled family
$\sqrt\omega R(\sqrt\omega x)$ at $\omega=1$ yields
\[
 L_+(R+x\cdot\nabla R)=-2R.
\]
By self-adjointness of $L_+$, \eqref{eq:Aeq}, and radial angular averaging,
\begin{align}
 2\int_{\R^2}RA\dd x
 &=\int_{\R^2}(R+x\cdot\nabla R)
 \left(2R^5+4R^2\partial_1^2R+2R(\partial_2R)^2\right)\dd x
 \notag\\
 &=\int_{\R^2}(R+x\cdot\nabla R)
 \left(2R^3-2R^5+R\abs{\nabla R}^2\right)\dd x.
 \label{eq:Aidentity1}
\end{align}
Two-dimensional scaling identities give
\[
 \int (R+x\cdot\nabla R)2R^3=\frac{E_Q}{2},
 \qquad
 \int (R+x\cdot\nabla R)(-2R^5)=-\frac43\int R^6.
\]
By radiality, regard $R$ as a function of $r:=|x|$.  From
$\partial_r^2R+r^{-1}\partial_rR=R-2R^3$ for $r>0$ and
\[
 \frac{\mathrm d}{\mathrm dr}\bigl(r^2R^2(\partial_rR)^2\bigr)
 =2r^2R(\partial_rR)^3+2r^2R^3\partial_rR-4r^2R^5\partial_rR,
\]
integration gives
\[
 \int R(x\cdot\nabla R)\abs{\nabla R}^2
 =\frac{E_Q}{4}-\frac23\int R^6.
\]
Thus the right-hand side of \eqref{eq:Aidentity1} equals
$\frac{3E_Q}{4}+\int R^2\abs{\nabla R}^2-2\int R^6$.  On the other hand, multiplying \eqref{eq:R} by $R^3$ and integrating gives
\begin{equation}\label{eq:R3identity}
 3\int R^2\abs{\nabla R}^2+\frac{E_Q}{2}-2\int R^6=0.
\end{equation}
Substitution proves \eqref{eq:Ainner}.
\end{proof}

The preceding identity reduces the sign of the quadratic energy correction to a one-sided integral estimate.

\begin{lemma}\label{lem:positive}
One has $\gamma_Q>0$.
\end{lemma}

\begin{proof}
Apply \eqref{eq:GN} to $R^2$ and use \eqref{eq:Pohozaev}.  Then
\[
 \int R^8\le4\int R^2\abs{\nabla R}^2.
\]
Since the positive function $R$ is nonconstant, $R^2$ and $R^4$ are not proportional in $L^2$, so strict Cauchy--Schwarz gives
\[
 \left(\int R^6\right)^2
 <2E_Q\int R^2\abs{\nabla R}^2.
\]
Combining this with \eqref{eq:R3identity} and squaring, with both sides positive, gives
\[
 9\left(\int R^2\abs{\nabla R}^2-\frac{E_Q}{18}\right)
  \left(\int R^2\abs{\nabla R}^2-\frac{E_Q}{2}\right)<0.
\]
Hence
\[
 \int R^2\abs{\nabla R}^2<\frac{E_Q}{2}.
\]
Finally, since $Q=\sqrt2R$,
\[
 \gamma_Q
 =2E_Q-\int Q^2\abs{\nabla Q}^2
 =4\left(\frac{E_Q}{2}-\int R^2\abs{\nabla R}^2\right)>0.
\]
\end{proof}

The two preceding lemmas now determine the second-order behavior of the exact energy.

\begin{proposition}[Energy expansion]\label{prop:energy}
As $\eps\to0$,
\begin{equation}\label{eq:energy-expansion}
 E(\Phi_\eps)=E_Q+\gamma_Q\eps^2+O(\eps^4).
\end{equation}
\end{proposition}

\begin{proof}
The smoothness of the branch in high Sobolev spaces and the identity
$U_{-\eps}=\overline{U_\eps}$ imply that $|U_\eps|^2$ is even in $\eps$.  Together with \eqref{eq:Uexp}, in the fixed $H^3$ norm,
\begin{align*}
 &\norm{\ii U_\eps+\eps\partial_1U_\eps
 -\ii R-2\eps\partial_1R
 -\ii\eps^2(A-\partial_1^2R)}_{H^3}
 =O(\eps^3),\\
 &\norm{(1+\eps^2\abs{U_\eps}^2)^{-2}
 -(1-2\eps^2R^2)}_{H^3}
 =O(\eps^4).
\end{align*}
Since $R$ is radial, \eqref{eq:Pohozaev} gives
$\int(\partial_1R)^2=\int(\partial_2R)^2=E_Q/4$; integrate
$\int R\partial_1^2R$ by parts.  Substituting the preceding expansions into \eqref{eq:energy-exact} and using \eqref{eq:Ainner}, we obtain
\begin{align*}
 E(\Phi_\eps)
 &=E_Q+\eps^2\left(\frac{3E_Q}{2}+4\int RA\right)+O(\eps^4)\\
 &=E_Q+\gamma_Q\eps^2+O(\eps^4).
\end{align*}
For completeness, we justify the order of the remainder.  Regard the right-hand side of \eqref{eq:energy-exact} as a function of $\eps$ and extend it at $\eps=0$ by $E_Q$ according to \eqref{eq:Qbelow-explicit}.  Since $U_{-\eps}=\overline{U_\eps}$, this extension is real valued, smooth, and even near zero; its first and third derivatives therefore vanish at zero.  The preceding calculation gives the second-order Taylor coefficient $\gamma_Q$, and the fourth-order Taylor formula yields \eqref{eq:energy-expansion}.
\end{proof}

\section{Persistent moving local energy and nonscattering}

The nonscattering argument compares the persistent traveling core of the exact solution with local decay for the free flow.  The free component is recorded first.

\begin{lemma}[Local decay of the free flow on moving unit balls]\label{lem:moving-decay}
If $F\in\dot H^1(\R^2;T_p\Sph)$, then
\begin{equation}\label{eq:free-moving-decay}
 \sup_{a\in\R^2}\norm{\nabla S(t)F}_{L^2(B(a,1))}\longrightarrow0
 \qquad (\abs{t}\to\infty).
\end{equation}
\end{lemma}

\begin{proof}
By the componentwise definition of $S(t)$, it suffices to prove the scalar statement.  For $g\in L^1(\R^2)\cap L^2(\R^2)$, the free kernel gives directly
\[
 \sup_{a\in\R^2}\norm{e^{\ii t\Delta}g}_{L^2(B(a,1))}
 \le\sqrt\pi\norm{e^{\ii t\Delta}g}_\infty
 \le\frac{1}{4\sqrt\pi|t|}\norm{g}_1\to0.
\]
For general $g\in L^2$, use the density of $L^1\cap L^2$ in $L^2$ and the $L^2$ unitarity of the free flow; the approximation error is also uniform in the center $a$.  For $F=(F_1,F_2,0)$, apply this to
$g=\partial_jF_1+\ii\partial_jF_2$, $j=1,2$, to obtain \eqref{eq:free-moving-decay}.
\end{proof}

We next show that the exact solution retains a uniform positive amount of gradient energy along its translation path.

\begin{proposition}[Moving local-energy core]\label{prop:moving-core}
For all sufficiently small $0<\eps<\eps_0$, the exact unit-ball lower bound \eqref{eq:moving-core} holds.
\end{proposition}

\begin{proof}
For $y\in\R^2$, at $x=(2\eps^{-1}t,0)+y$, formula \eqref{eq:zeps} gives
\begin{align*}
 \abs{\partial_1z_\eps(t,(2\eps^{-1}t,0)+y)}
 &=\abs{\ii U_\eps(y)+\eps\partial_1U_\eps(y)},\\
 \abs{\partial_2z_\eps(t,(2\eps^{-1}t,0)+y)}
 &=\eps\abs{\partial_2U_\eps(y)}.
\end{align*}
Since $U_\eps\to R$ in $H^1$,
\begin{align*}
 &\int_{B((2\eps^{-1}t,0),1)}\abs{\nabla z_\eps(t,x)}^2\dd x\\
 &\quad=\int_{B(0,1)}
 \left(\abs{\ii U_\eps+\eps\partial_1U_\eps}^2
       +\eps^2\abs{\partial_2U_\eps}^2\right)\dd y
 \longrightarrow\int_{B(0,1)}R^2\dd y
\end{align*}
uniformly in $t\in\R$.  For every smooth $z:\R^2\to\C$, inverse stereographic projection satisfies the pointwise identity
\[
 \abs{\nabla\mathfrak s(z)}^2
 =\frac{4\abs{\nabla z}^2}{(1+\abs{z}^2)^2}.
\]
Using \eqref{eq:chart-small} and $Q=\sqrt2R$, we obtain
\[
 \int_{B((2\eps^{-1}t,0),1)}|\nabla\Phi_\eps(t,x)|^2\dd x
 \longrightarrow 2\int_{B(0,1)}Q^2\dd x>0
\]
uniformly in $t$.  After decreasing $\eps_0$, one half of this limit gives \eqref{eq:moving-core}.
\end{proof}

\begin{proof}[Proof of Theorem~\ref{thm:main}]
Global smoothness, degree zero, and the relative-solitary-wave identity follow from \eqref{eq:zeps}--\eqref{eq:chart-small}.  The energy expansion follows from Lemma~\ref{lem:positive} and Proposition~\ref{prop:energy}.  Since $\gamma_Q>0$, sufficiently small positive parameters satisfy $E(\Phi_\eps)>E_Q$.  Lemma~\ref{lem:Qbelow}, together with $E(\Phi_\eps)\to E_Q$, gives \eqref{eq:strict-sub4pi} after decreasing $\eps_0$.  Proposition~\ref{prop:moving-core} gives the moving local-energy lower bound.

It remains to prove nonscattering.  We treat positive time; negative time is identical.  Suppose, to the contrary, that there exists
$U_+\in\dot H^1(\R^2;T_p\Sph)$ satisfying \eqref{eq:scattering-def}.  On the moving ball
$B((2\eps^{-1}t,0),1)$, Lemma~\ref{lem:moving-decay} gives
\[
 \norm{\nabla S(t)U_+}_{L^2(B((2\eps^{-1}t,0),1))}\to0.
\]
The scattering assumption also gives
\[
 \norm{\nabla\Phi_\eps(t)-\nabla S(t)U_+}_{L^2(B((2\eps^{-1}t,0),1))}
 \le
 \norm{\Phi_\eps(t)-p-S(t)U_+}_{\dot H^1}\to0.
\]
Thus the local gradient energy of the exact solution tends to zero in the same moving ball, contradicting \eqref{eq:moving-core}.  This proves nonscattering in both time directions.
\end{proof}

\begin{proof}[Proof of Corollary~\ref{cor:energy-interval}]
The proof of Proposition~\ref{prop:energy} shows that the value of \eqref{eq:energy-exact} extends smoothly and evenly to $\eps=0$ with value $E_Q$, and
\[
 \frac{\mathrm d}{\mathrm d\eps}E(\Phi_\eps)
 =2\gamma_Q\eps+O(\eps^3)>0
\]
for all sufficiently small $\eps>0$.  Decrease $\eps_0$ so that the energy is strictly increasing on $(0,\eps_0)$.  Since its limit at zero is $E_Q$, continuity and strict monotonicity give the interval identity in \eqref{eq:energy-image}; \eqref{eq:strict-sub4pi} gives the upper bound and the stated inclusion.
\end{proof}

\end{document}